\documentclass[11pt]{amsart}
\usepackage[T1]{fontenc}
\usepackage{lmodern,amsmath,amssymb,amsthm,mathtools}
\usepackage[a4paper,margin=28mm]{geometry}
\usepackage{xcolor,enumitem}
\definecolor{InkBlue}{HTML}{000080}
\definecolor{eqbrown}{HTML}{6B542E}
\definecolor{citered}{HTML}{800020}
\usepackage[colorlinks=true,linkcolor=InkBlue,citecolor=citered,
 urlcolor=InkBlue,pdfborder={0 0 0},bookmarksdepth=1,
 pdfauthor={Zhengyu Hu and Zihao Huang},
 pdftitle={Termination and finiteness of log canonical MMPs with an ample divisor in the boundary}]{hyperref}
\newcommand{\biblink}[2]{{\hypersetup{urlcolor=eqbrown}\href{#1}{#2}}}
\makeatletter
\renewcommand{\tagform@}[1]{\maketag@@@{\color{eqbrown}\hypersetup{linkcolor=eqbrown}%
 (\ignorespaces#1\unskip\@@italiccorr)}}
\makeatother
\newcommand{\C}{\mathbb C}
\newcommand{\Q}{\mathbb Q}
\newcommand{\R}{\mathbb R}
\newcommand{\eps}{\varepsilon}
\newcommand{\M}{\mathbf M}
\newcommand{\cO}{\mathcal O}
\newcommand{\bir}{\dashrightarrow}
\newcommand{\fl}[1]{\lfloor #1\rfloor}
\DeclareMathOperator{\NE}{NE}
\DeclareMathOperator{\divi}{div}
\DeclareMathOperator{\vol}{vol}
\DeclareMathOperator{\Supp}{Supp}
\DeclareMathOperator{\coeff}{coeff}
\DeclareMathOperator{\Nklt}{Nklt}
\newtheorem{theorem}{Theorem}[section]
\newtheorem{proposition}[theorem]{Proposition}
\newtheorem{corollary}[theorem]{Corollary}
\newtheorem{lemma}[theorem]{Lemma}
\theoremstyle{definition}
\newtheorem{example}[theorem]{Example}
\newtheorem*{definition}{Definition}
\setlist[enumerate]{label=\textup{(\roman*)},leftmargin=2.2em}
\AtBeginDocument{%
  \addtolength{\abovedisplayskip}{0pt minus 1.25pt}%
  \addtolength{\belowdisplayskip}{0pt minus 1.25pt}}
\title[Termination and finiteness of log canonical MMPs]{Termination and finiteness of log canonical MMP\MakeLowercase{s}\\
with an ample divisor in the boundary}
\author{Zhengyu Hu}
\email[Zhengyu Hu]{zhengyuhu16@gmail.com}
\author{Zihao Huang}
\email[Zihao Huang]{zhhuang25@m.fudan.edu.cn}
\date{December 21, 2026}
\begin{document}

\begin{abstract}
Let $(X,\Delta)$ be a log canonical (lc) pair projective over a normal
quasi-projective variety $Z$ over $\C$. We allow $\R$-boundaries
and non-$\Q$-factorial $X$. If $\Delta$ contains an effective
$\R$-Cartier divisor ample over $Z$, then every $(K_X+\Delta)$-minimal
model program (MMP) over $Z$ terminates. The lengths are uniformly
bounded and only finitely many sequences occur. For special
termination we use adjunction to finite covers of lc centers.

As a consequence, for any lc pair $(X,B)$ projective over $Z$,
every $(K_X+B)$-MMP over $Z$ with scaling of a relatively ample
$\R$-Cartier divisor terminates. Only finitely many sequences occur
as the scaling class varies in a compact subset of $\operatorname{Amp}(X/Z)$.

Let $X$ be a normal projective variety and $\mathcal K\subset N^1(X)$
a compact set such that for each $[D]\in\mathcal K$, $-K_X+sD$ is big
for some $s\in\R$. For fixed $\eps>0$, the $(K_X+B)$-MMPs of
$\eps$-lc pairs with $[K_X+B]\in\mathcal K$ have uniformly bounded
length and yield only finitely many marked models and marked Mori
fiber spaces. If $\mathcal K$ is a rational polytope and such pairs
exist, the same holds for all $D$-MMPs on a rational subpolytope
containing a neighborhood of the closure of these adjoint classes
in $\mathcal K$. We give finite polyhedral decompositions for this
subpolytope and for polytopes of scaling classes.
\end{abstract}
\maketitle
\markboth{ZHENGYU HU AND ZIHAO HUANG}{TERMINATION AND FINITENESS OF LOG CANONICAL MMPs}

\section{Introduction}

Throughout the paper we work over $\C$ with quasi-projective varieties and
$\R$-boundaries. In a minimal model program (MMP) over a normal
variety $Z$ we count only birational steps. We compare sequences up
to isomorphisms over $Z$ commuting with the maps from $X$.
We include the final Mori fiber space, if any, and ignore scaling
divisors and numbers.

\begin{theorem}\label{thm:ample}
Let $(X,\Delta)$ be a log canonical \textup{(lc)} pair and
$X\to Z$ a projective morphism. Suppose that $\Delta\geq A\geq 0$
for some $\R$-Cartier divisor $A$ ample over $Z$.
Then there is an integer $N$, depending only on $(X/Z,\Delta)$,
such that every $(K_X+\Delta)$-MMP over $Z$ terminates after at
most $N$ steps. Moreover, only finitely many sequences occur.
\end{theorem}

Without the ample part, infinitely many first flips can occur even
when $\Delta$ and $K_X+\Delta$ are big. Following Y.~Gongyo \cite[Example~5.6]{Gon},
O.~Fujino \cite[Example~4.5.9]{Fuj17} constructed such a projective
purely log terminal pair of dimension three.

Suppose in Theorem~\ref{thm:ample} that $Z$ is a point. If $X$ is of
Kawamata log terminal (klt) type, $\Delta$ is $\R$-linearly equivalent
to a big klt boundary and the bound follows from K.~Hashizume
\cite[Theorem~1.1]{Hash}. For $\Q$-factorial $X$, Z.~Hu proved
termination with scaling \cite[Theorem~6.6]{Hu17}. Without
$\Q$-factoriality a flip can increase the Picard number
\cite[Remark~6.7]{Hu17}.

Let $(X,B)$ be an lc pair projective over $Z$ with a log minimal
model over $Z$ or with $K_X+B$ not pseudo-effective over $Z$.
For $A$ ample on $X$ with $(X,B+A)$ lc and $K_X+B+A$ nef over $Z$,
K.~Hashizume and Z.~Hu \cite[Theorem~1.7]{HH20} proved termination
for some $(K_X+B)$-MMP over $Z$ with scaling of $A$. We prove
termination for all such MMPs, as expected in \cite[Section~1]{HH20},
and allow initial scaling numbers above $1$.

\begin{corollary}\label{cor:scaling}
Let $(X,B)$ be an lc pair projective over $Z$ and $A$ be an ample
$\R$-Cartier divisor over $Z$.
Then there is an integer $N$, depending only on $(X/Z,B)$ and $A$,
such that every $(K_X+B)$-MMP over $Z$ with scaling of $A$
terminates after at most $N$ steps.
\end{corollary}

In Z.~Hu's decomposition \cite[Proposition~6.3 and Corollary~6.4]{Hu17},
the boundaries in a chamber have a common weak lc model.
Several steps can occur over the same ample model at a single
scaling number. We fix $(X,B)$ and subdivide a polytope of scaling
classes according to the possible MMP sequences.

\begin{theorem}[Polyhedral decomposition for scaling classes]\label{thm:compact}
Let $(X,B)$ be an lc pair projective over $Z$ and let
$\mathcal H\subset\operatorname{Amp}(X/Z)$ be compact. For $\alpha\in\mathcal H$
let $\Sigma(\alpha)$ be the set of all $(K_X+B)$-MMP sequences
over $Z$ with scaling class $\alpha$. Then the following hold.
\begin{enumerate}
\item The union $\bigcup_{\alpha\in\mathcal H}\Sigma(\alpha)$ is finite.
\item If $\mathcal H$ is a polytope, then it admits a finite polyhedral
decomposition such that $\Sigma(\alpha)$ is constant on the relative
interior of each cell.
\end{enumerate}
\end{theorem}

\smallskip
\noindent\textbf{Example (scaling classes).}
Without the compactness assumption on $\mathcal H$, finiteness in
Theorem~\ref{thm:compact}(i) can fail even on a smooth surface.
On the surface $X$ of
\cite[Example~4-2-3]{KMM} used by K.~Hashizume
\cite[Example~8.4]{Hash}, each $K_X$-MMP has at most $\rho(X)$ steps,
but any of the infinitely many $(-1)$-curves can be contracted first.
Indeed, any $(K_X+B)$-negative extremal contraction $f\colon X\to Y$
over $Z$ can occur first. For $H$ ample over $Z$ on $Y$ and $m\gg0$,
$A=mf^*H-(K_X+B)$ is ample over $Z$ and $K_X+B+A=mf^*H$ vanishes
precisely on the contracted ray.

\smallskip
\noindent\textbf{Example (weak lc models).}
In \cite[Theorem~E]{BCHM}, $X$ is of klt type. Without this assumption
a fixed lc pair $(X,H)$ with $H$ ample can have infinitely many weak lc models.
We use J.~Koll\'ar's construction \cite[Example~37.1]{Kol18}
with the elliptic quotients in \cite[Remark~3.10]{LL}.
Let $E$ be an elliptic curve and $X$ the projective cone over
a projectively normal embedding of $E\times E$. Let $H$ be a
general hyperplane section avoiding the vertex. The blow-up
$p\colon W\to X$ of the vertex is a $\mathbb P^1$-bundle
$q\colon W\to E\times E$. The exceptional divisor $S$ and
$p^*H$ are disjoint sections. By the projective bundle formula,
$$
 K_W+S+p^*H=p^*(K_X+H),\qquad K_X+H\sim0 .
$$
Hence $(X,H)$ is lc.

For each integer $m>0$ let $\phi_m\colon E\times E\to E$ send
$(x,y)$ to $x+my$. In the Stein factorization
$W\to Y_m\to X\times E$ of $(p,\phi_m\circ q)$ the first map
contracts precisely the fibers of $\phi_m$ on $S$. Hence
$h_m\colon Y_m\to X$ is small and crepant, and $(Y_m,h_m^*H)$ is
a minimal model of $(X,H)$ by \cite[Definition~4.2]{HL}.
The kernels of the $\phi_m$ differ, so no two $Y_m$ are isomorphic over~$X$.

\smallskip
\noindent\textbf{Sketch of proof.}
In Theorem~\ref{thm:ample} we take $A$ general over $Z$. On a
divisorial log terminal (dlt) modification let $E$ be a component
of the round-down dominating an lc center $V$. If $\dim E>\dim V$,
the pullback of $A|_V$ to $E$ is not big over $Z$. In the Stein
factorization $E\xrightarrow{g}S\xrightarrow{\rho}V$ the
discriminant of $g$ satisfies $B_S\geq\rho^*(A|_V)$.

While the steps are isomorphisms at the generic points of the
transforms $V_i$, the moduli b-divisor stays fixed. The map on
the covers is crepant exactly when the step is an isomorphism
near $V_i$ (Proposition~\ref{prop:comparison}). By
Lemma~\ref{lem:choices}(i) $\Q$-factorial dlt modifications of the
covers have big boundary over $Z$. We deduce special termination
from klt termination with big boundary by induction on $\dim V$
(Proposition~\ref{prop:special}). By Lemma~\ref{lem:choices}(ii),
there are finitely many choices at each step.

In Proposition~\ref{prop:klt}(ii) we prove that MMPs over $Z$
for a polytope of big klt boundaries on a $\Q$-factorial variety
reach only finitely many marked models. By lifting we deduce (i),
the relative termination used in Lemma~\ref{lem:avoid}.
We follow K.~Hashizume's induction on the bases of Mori fiber spaces
and reverse MMPs of uniformly bounded length \cite[Sections~3--7]{Hash}. Up to
$\R$-linear equivalence over $Z$ each boundary contains $2aH$ for
a fixed ample $\Q$-boundary $aH$. By moving part of $aH$, we preserve
the flips and obtain the uniform klt bound \eqref{eq:uniform}
on the models $Y$ reached by these flips. We need finiteness of the extremal ray
functions only for auxiliary MMPs from $(Y,aH_Y)$
(Lemma~\ref{lem:rays}).

Suppose an MMP in Corollary~\ref{cor:scaling} is infinite. We rescale
$A$, take a general effective representative over $Z$, and write
$\lambda$ for the scaling limit. If $\lambda>0$, the same sequence is a
$(K_X+B+\delta A)$-MMP for $0<\delta<\lambda$, contrary to
Theorem~\ref{thm:ample}. If $\lambda=0$, then $K_X+B$ is pseudo-effective
over $Z$ and $(X,B)$ has a log minimal model over $Z$ by
\cite[Theorem~1.1]{HJL} and \cite[Corollary~3.7]{Bir12}. Since all
scaling numbers are positive, termination follows from
\cite[Theorem~1.9(iii)]{Bir12}.

We enclose $\mathcal H$ of Theorem~\ref{thm:compact} in a polytope
in $\operatorname{Amp}(X/Z)$. For each initial segment, the possible
scaling classes form a closed subpolytope and only finitely many
contractions can follow. Compactness then reduces finiteness
to termination for a fixed class.

\smallskip
\noindent\textbf{Varying the boundary (Section~\ref{sec:vary}).}
A pair is $\eps$-lc if all log discrepancies are at least $\eps$.

\begin{definition}\phantomsection\label{def:marked}
A \emph{marked model} of $X$ over $Z$ is a normal variety $Y$
projective over $Z$, together with a birational map
$\phi\colon X\bir Y$ over $Z$. The map $\phi$ may contract divisors.
We compare two such models by a $Z$-isomorphism
$\alpha\colon Y\to Y'$ with $\alpha\phi=\phi'$.
For a \emph{marked Mori fiber space} we also include a Mori fiber space
$h\colon Y\to T$ and require a $Z$-isomorphism
$\beta\colon T\to T'$ with $\beta h=h'\alpha$. We ignore boundaries and
the steps leading to $Y$.
\end{definition}

\begin{theorem}[Polyhedral decomposition for adjoint classes]\label{thm:vary}
Let $X$ be a normal projective variety. Let $\eps>0$ and let
$\mathcal K$ be a compact subset of the open double cone
$$
 \mathcal C_X=\{[D]\in N^1(X)\mid -K_X+sD
                 \text{ is big for some }s\in\R\},
$$
where $D$ ranges over $\R$-Cartier divisors. For $S\subseteq N^1(X)$, let
$$
 \mathcal A_\eps(S)=\{[K_X+B]\in S\mid (X,B)\text{ is }\eps\text{-lc}\},
 \qquad \mathcal U_X=\bigcup_{\delta,t>0}t\mathcal A_\delta(\mathcal C_X).
$$
For $\eps$-lc pairs $(X,B)$ with $[K_X+B]\in\mathcal K$, the following
hold for $(K_X+B)$-MMPs.
\begin{enumerate}
\item Only finitely many marked models and marked Mori fiber spaces occur.
\item The number of steps is bounded in terms of $X,\eps$ and $\mathcal K$.
\item If $\mathcal K$ is a rational polytope and
$\mathcal A_\eps(\mathcal K)\ne\varnothing$, there is a rational
polytope $\mathcal P\subseteq\mathcal K$ with
$$
 \overline{\mathcal A_\eps(\mathcal K)}
 \subseteq\operatorname{Int}_{\mathcal K}\mathcal P
 \subseteq\mathcal P\subseteq\mathcal U_X.
$$
For $[D]\in\mathcal P$, $D$-MMPs exist and satisfy \textup{(i)} and
\textup{(ii)}. Finitely many rational hyperplanes through the origin
cut $\mathcal P$ into cells. The set of $D$-MMP sequences is
constant on the relative interior of each cell.
\end{enumerate}
\end{theorem}

Even for a rational polytope $\mathcal K$, the cone generated by
$\mathcal A_\eps(\mathcal K)$ is not necessarily polyhedral.

If $K_X$ is $\Q$-Cartier, then
$\mathcal C_X=\{\alpha\in N^1(X)\mid
(-[K_X]+\R\alpha)\cap\operatorname{Big}(X)\ne\varnothing\}$.

By compactness, for each $[D]\in\mathcal K$ we can take $s$ from a
fixed finite set so that $-K_X+sD$ remains big after subtracting
the same ample divisor.
The number of flips can be unbounded
without this uniform positivity (Example~\ref{ex:omega}, with
$\eps=1/2$) or without a common $\eps>0$ (Example~\ref{ex:epsilon},
with $-K_X$ big).

For fixed $X$ and $\eps$, (i) and (ii) hold if $-(K_X+B)$ is big, or if
$-K_X$ is big and $B$ has bounded degree (Corollary~\ref{cor:vary}).
On a fixed projective $X$ of klt type, Theorem~\ref{thm:compact}(i)
holds uniformly for lc pairs with $-(K_X+B)$ pseudo-effective
(Corollary~\ref{cor:lc-scaling}).

\smallskip
\noindent\textbf{AI disclosure.} We directed the research and used AI tools
to develop the arguments and draft the paper. We revised the proofs
and take full responsibility for the results and proofs.

\section{Lifting to dlt modifications}

We use the standard results of \cite{BCHM} on the klt MMP.

For generalized pairs (g-pairs) $(X/Z,\Delta,\M)$ we follow
\cite[Section~2]{HL}. Here $X$ is normal and projective over $Z$,
$\Delta\geq0$, and $\M$ is a b-divisor descending to a nef divisor
over $Z$ on a higher model. We assume $K_X+\Delta+M_X$ is
$\R$-Cartier, where $M_X$ is the trace of $\M$. On a normal
birational model $p\colon W\to X$ we write
$$
 K_W+\Delta_W+M_W=p^*(K_X+\Delta+M_X).
$$
The log discrepancy of a prime divisor $G$ on $W$ is
$a(G,X,\Delta,\M)=1-\coeff_G\Delta_W$. A g-pair is lc
(resp.\ klt) if all log discrepancies are nonnegative
(resp.\ positive). An lc place has log discrepancy zero. We call
its image on $X$ an lc center and denote the union of the lc
centers by $\Nklt(X,\Delta,\M)$. We omit $\M$ for usual pairs.
We understand bigness over $Z$ relative to the image of $X$.
An $\R$-divisor $F$ on $X$ is big over $Z$ if
$F\sim_{\R,Z}A+E$ for an $\R$-Cartier divisor $A$ ample over $Z$
and an effective $\R$-divisor $E$ \cite[Definition~3.1.1(1), (7)]{BCHM}.
If $P$ is an $\R$-Cartier divisor with $P\equiv_Z0$, then
$$
 F+P\sim_{\R,Z}(A+P)+E
$$
and $A+P$ is ample over $Z$. Hence the conditions on $D$ in
Theorems~\ref{thm:vary} and~\ref{thm:relative-vary} depend only on
its numerical class.

A small birational morphism over $Z$ is an isomorphism in codimension
one on the generic fibers over the image in $Z$. For each integer
$m>0$, the sections of $\lfloor mF\rfloor$ on one generic fiber
coincide with those of the strict transform on the other. Hence
strict transform preserves bigness over $Z$.

\smallskip
\noindent\textbf{Setup.} Throughout this section we consider lc g-pairs
$(X_i/Z,\Delta_i,\M)$ and diagrams over $Z$
\begin{equation}\label{eq:step}
 X_i\xrightarrow{f_i}T_i\xleftarrow{f_i^+}X_{i+1},
 \qquad i\geq0,
\end{equation}
where both morphisms are projective and birational, $T_i$ is
normal, $f_i^+$ is small, and $\Delta_{i+1}$ is the pushforward
of $\Delta_i$. We take compatible canonical divisors on all models. Suppose that
$$
 -(K_{X_i}+\Delta_i+M_{X_i})\quad\text{and}\quad
 K_{X_{i+1}}+\Delta_{i+1}+M_{X_{i+1}}
$$
are ample over $T_i$. We call \eqref{eq:step} a \emph{step of the MMP}
if $f_i$ contracts a single extremal ray.

Let $C_i\subset T_i$ be the union of the images of the exceptional
loci of the two morphisms. We denote the projections of the
normalization $W_i$ of the graph by $p_i,q_i$. Let
\begin{equation}\label{eq:graph}
 R_i=p_i^*(K_{X_i}+\Delta_i+M_{X_i})
     -q_i^*(K_{X_{i+1}}+\Delta_{i+1}+M_{X_{i+1}}).
\end{equation}

\begin{lemma}\label{lem:graph}
In \eqref{eq:step} we have
\begin{equation}\label{eq:support}
 R_i\geq0,\qquad
 \Supp R_i=(f_i p_i)^{-1}C_i=(f_i^+q_i)^{-1}C_i .
\end{equation}
In particular, the log discrepancy of a prime divisor over $X_i$
increases strictly if and only if its center maps into $C_i$.
\end{lemma}
\begin{proof}
The inequality in \eqref{eq:support} follows from the negativity lemma
for $q_i$. The equalities of sets follow from the ampleness of $-R_i$
over $T_i$.
\end{proof}

On finite covers of lc centers we use the next lemma even when
$\rho(X_i/T_i)>1$.

\begin{lemma}[\cite{HL}, Proposition~5.6\textup{(1)--(4)}]\label{lem:lift}
Let $h_0\colon Y_0\to X_0$ be a $\Q$-factorial dlt modification
of $(X_0/Z,\Delta_0,\M)$. Then \eqref{eq:step} lifts to
$$
\begin{array}{ccc}
 (Y_i,\Theta_i,\M)&\dashrightarrow&(Y_{i+1},\Theta_{i+1},\M)\\
 \downarrow{\scriptstyle h_i}&&\downarrow{\scriptstyle h_{i+1}}\\
 (X_i,\Delta_i,\M)&\dashrightarrow&(X_{i+1},\Delta_{i+1},\M)
\end{array}
$$
where each $h_i$ is a $\Q$-factorial dlt modification.
The upper maps are finite sequences of steps of a
$(K_{Y_0}+\Theta_0+M_{Y_0})$-MMP over $Z$, run over $T_i$
for the $i$-th diagram. Each nontrivial diagram contributes at
least one step.
\end{lemma}

We lift one diagram at a time. The lifted steps are isomorphisms
over $T_i\setminus C_i$ since the log canonical divisor there is
pulled back from $T_i$. The $h_i$ are crepant and extract only
lc places \cite[Definition-Lemma~2.13]{HL}.

\begin{lemma}\label{lem:avoid}
In \eqref{eq:step} suppose that $f_i^{-1}C_i$ is disjoint from
$\Nklt(X_i,\Delta_i,\M)$ for all $i$. If the boundary $\Theta_0$
on some dlt modification in Lemma~\ref{lem:lift} is big over $Z$,
then only finitely many diagrams are nontrivial. Equivalently,
$C_i\ne\emptyset$ for only finitely many $i$.
\end{lemma}
\begin{proof}
We lift the sequence starting from that modification.
Since $h_i(\Supp\fl{\Theta_i})\subseteq\Nklt(X_i,\Delta_i,\M)$,
each step over $T_i$ is an isomorphism near $\Supp\fl{\Theta_i}$.
Hence for $0<\epsilon<1$ the lifted steps
form an MMP over $Z$ on
$$
 K_{Y_0}+\Theta_0-\epsilon\fl{\Theta_0}+M_{Y_0}.
$$
The g-pair is now klt. Moreover,
$\Theta_0-\epsilon\fl{\Theta_0}\geq (1-\epsilon)\Theta_0$ is big
over $Z$, and $M_{Y_0}$ is pseudo-effective over $Z$ as the
pushforward of a nef divisor over $Z$.
By \cite[Lemma~2.16(1)]{HL}, we have a klt pair $(Y_0,\Xi)$ such that
$\Xi$ is big over $Z$ and
$$
 K_{Y_0}+\Xi\sim_{\R,Z}
 K_{Y_0}+\Theta_0-\epsilon\fl{\Theta_0}+M_{Y_0}.
$$
Pushing forward the relative $\R$-linear equivalence at each step,
we see that the lifted sequence is a $(K_{Y_0}+\Xi)$-MMP over $Z$.
By Proposition~\ref{prop:klt}(i) the sequence terminates.
\end{proof}

\section{Adjunction to an lc center}\label{sec:centers}

Let $V$ be an lc center of an lc pair $(X/Z,\Delta)$. We take a
$\Q$-factorial dlt modification $h\colon(Y,\Theta)\to(X,\Delta)$
on which some component $E$ of $\fl{\Theta}$ dominates $V$.
Indeed, on a log resolution $w\colon W\to X$ carrying an lc place
with center $V$, let $\Theta_W$ be the strict transform of
$\Delta$ plus the reduced exceptional divisor. Then
$$
 K_W+\Theta_W=w^*(K_X+\Delta)+N,\qquad N\geq0
$$
with $N$ exceptional. We run a $(K_W+\Theta_W)$-MMP over $X$
with scaling of an ample divisor. By the negativity lemma as in
\cite[Theorem~3.4]{Bir12}, the MMP
terminates and contracts precisely the components of $N$.
In particular, no lc place of $(X,\Delta)$ on $W$ is contracted.

By adjunction and Stein factorization we have
\begin{equation}\label{eq:adj}
 K_E+\Gamma=(K_Y+\Theta)|_E,\qquad
 E\xrightarrow{g} S\xrightarrow{\rho}V.
\end{equation}
Here $(E,\Gamma)$ is dlt, $g$ has connected fibers and $\rho$ is
finite. We take $D\sim_\R K_X+\Delta$ such that $V\not\subset\Supp D$
and let $L=\rho^*(D|_V)$. Since $K_E+\Gamma\sim_\R g^*L$ and
$\Gamma\geq0$, $g$ is lc-trivial. Indeed, on a log resolution
the round-up of the modified discrepancy divisor is effective
and exceptional over $E$, and $g_*\cO_E=\cO_S$.

By the canonical bundle formula
\cite[Definition~3.1 and Theorem~3.10]{Hu20},
\begin{equation}\label{eq:cbf}
 L=K_S+B_S+M_S,
\end{equation}
where $B_S$ is the discriminant and $\M$ is a nonnegative linear
combination of nef $\Q$-Cartier b-divisors.
On any model of $S$ the discriminant coefficient at a prime
divisor $Q$ is one minus the lc threshold of the pullback of
$Q$ over $\eta_Q$, computed on a crepant model of $(E,\Gamma)$.

\begin{lemma}\label{lem:adj}
In \eqref{eq:adj} and \eqref{eq:cbf} the following hold.
\begin{enumerate}
\item $(S/Z,B_S,\M)$ is lc. The image of any lc center on $S$
is an lc center of $(X,\Delta)$ properly contained in $V$.
\item If $\dim X$ is fixed and the coefficients of $\Delta$
belong to a fixed finite set, then the coefficients of $B_S$
satisfy the descending chain condition \textup{(DCC)}.
\item If $\Delta\geq A\geq0$ for an $\R$-Cartier divisor $A$ and
$\Supp A$ contains no lc center, then $B_S\geq\rho^*(A|_V)$.
\end{enumerate}
\end{lemma}
\begin{proof}
(i) All the thresholds are nonnegative. On $S$ they are at most
one since $\Gamma\geq0$ and a local equation of a prime divisor
pulls back with positive integral multiplicity above the generic
point. Hence $B_S\geq0$ and the g-pair is lc.
An lc center on $S$ is dominated by an lc center on $E$
\cite[Remark~3.25(1)]{Hu20}. Now we use dlt adjunction,
crepancy of $h$ and finiteness of $\rho$ to deduce (i).

(ii) Each coefficient of $\Theta$ is either a coefficient of $\Delta$ or $1$.
By \cite[Proposition~3.4.1 and Lemma~4.1]{HMX}
the coefficients of $\Gamma$ satisfy the DCC. For a prime
divisor $Q$ on $S$, $g^*Q$ is integral over a neighborhood of
$\eta_Q$. Shrinking this neighborhood, we can assume that
the threshold over $\eta_Q$ is the lc threshold of $g^*Q$ with
respect to $(E,\Gamma)$.
By \cite[Theorem~1.1]{HMX} these thresholds satisfy the ascending
chain condition, which proves (ii).

(iii) Let $Q$ be a prime divisor on $S$. Since $h$ extracts only lc places, $\Theta-h^*A$ is effective
and has coefficient one along $E$. By adjunction,
$$
 \Gamma-g^*\rho^*(A|_V)\geq0 .
$$
Subtracting $g^*\rho^*(A|_V)$ increases the threshold over
$\eta_Q$ by $\coeff_Q\rho^*(A|_V)$. The new threshold is at
most one, so $B_S\geq\rho^*(A|_V)$.
\end{proof}

Now let \eqref{eq:step} be a $(K_X+\Delta)$-MMP over $Z$, where
$(X_0,\Delta_0)=(X,\Delta)$. Suppose that each step is an
isomorphism at the generic point of the transform $V_i$ of
$V=V_0$. Starting from $h_0=h$, we lift the MMP to $\Q$-factorial
dlt modifications $h_i\colon(Y_i,\Theta_i)\to(X_i,\Delta_i)$ as in
Lemma~\ref{lem:lift}. The strict transform $E_i$ of $E$ on $Y_i$
dominates $V_i$.

Let $D_i$ be the pushforward of $D$. By \eqref{eq:adj} and
\eqref{eq:cbf} on each model we have
$$
 E_i\xrightarrow{g_i} S_i\xrightarrow{\rho_i} V_i,\qquad
 L_i=\rho_i^*(D_i|_{V_i})=K_{S_i}+B_{S_i}+M^{(i)}_{S_i}.
$$
The fields $\C(S_i)$ are all equal to the relative algebraic
closure of $\C(V)$ in $\C(E)$. Let $T'_i$ be the normalization of
$f_i(V_i)$ in this field. We have projective birational morphisms
\begin{equation}\label{eq:induced}
 S_i\xrightarrow{u_i}T'_i\xleftarrow{u_i^+}S_{i+1}.
\end{equation}

By restriction and finite pullback, $-L_i$ and $L_{i+1}$ are
ample over $T'_i$. We do not assume that $u_i^+$ is small.

\begin{proposition}\label{prop:comparison}
For the finite covers $\rho_i\colon S_i\to V_i$ the following hold.
\begin{enumerate}
\item The moduli b-divisor $\M^{(i)}$ is independent of $i$.
We denote it by $\M$.
\item Let $\alpha\colon S'\to S_i$ and $\beta\colon S'\to S_{i+1}$
be a common resolution of the map in \eqref{eq:induced}. Then
\begin{equation}\label{eq:base}
 P_i:=\alpha^*L_i-\beta^*L_{i+1}\geq0,\qquad
 \Supp P_i=(u_i\alpha)^{-1}(C_i\times_{T_i}T'_i).
\end{equation}
In particular, $P_i=0$ if and only if $f_i(V_i)\cap C_i=\emptyset$.
For any prime divisor $G$ over $S_i$,
$$
 a(G,S_{i+1},B_{S_{i+1}},\M)-a(G,S_i,B_{S_i},\M)
 =\operatorname{ord}_G P_i\geq0 .
$$
The log discrepancy increases strictly if and only if the center
of $G$ on $T'_i$ maps into $C_i$.
\end{enumerate}
\end{proposition}
\begin{proof}
We use the normalization $W_i$ of the graph
of $X_i\bir X_{i+1}$ introduced before Lemma~\ref{lem:graph}.
Since the step is an isomorphism at
$\eta_{V_i}$ and $S'$ is normal, $\rho_i\alpha$ and
$\rho_{i+1}\beta$ induce a morphism $\tau\colon S'\to W_i$
such that $\tau(S')\not\subset\Supp R_i$. By~\eqref{eq:graph},
$$
 P_i=\tau^*(p_i^*D_i-q_i^*D_{i+1})=\tau^*R_i.
$$
Hence \eqref{eq:base} follows from \eqref{eq:support}.

On a common log resolution of $Y_i$ and $Y_{i+1}$ dominating $W_i$,
let $E'$ be the strict transform of $E_i$. The two crepant
boundaries have coefficient one along $E'$ and their difference
is the pullback of $R_i$. We take residues along $E'$ using the
same rational form with a simple pole along $E'$. By adjunction
on $E'$ and pullback to a higher model $E''$ over $S'$, we get
$$
 b_i^*(K_{E_i}+\Gamma_i)-b_{i+1}^*(K_{E_{i+1}}+\Gamma_{i+1})
 =v^*P_i ,
$$
where $b_j\colon E''\to E_j$ and $v\colon E''\to S'$ are the
induced morphisms.

Let $Q$ be a prime divisor on $S'$ and $t_i,t_{i+1}$ the two
thresholds over $\eta_Q$. Since the adjoint pullbacks differ by
$v^*P_i$, we have $t_i=t_{i+1}-\coeff_Q P_i$. For $j=i,i+1$, let $B_{S'}^{(j)}$ and
$M_{S'}^{(j)}$ be the discriminant and moduli part of $g_j$ on $S'$.
Then
\begin{align*}
 B_{S'}^{(i)}-B_{S'}^{(i+1)}&=P_i,\\
 M_{S'}^{(i)}-M_{S'}^{(i+1)}
 &=\alpha^*L_i-\beta^*L_{i+1}-(B_{S'}^{(i)}-B_{S'}^{(i+1)})=0.
\end{align*}
The same calculation on higher models proves (i). On such a model
carrying $G$, we take the coefficient of $G$ in the first equality
to obtain the discrepancy formula.
\end{proof}

\section{Special termination}\label{sec:special}

On the covers in Section~\ref{sec:centers} we compare discrepancies
as in \cite[proof of Theorem~4.18]{Hu25}.

\begin{lemma}\label{lem:dcc}
Let $(S_i/Z,B_i,\M)$ be birational lc g-pairs with the same
moduli b-divisor. Suppose the coefficients of the $B_i$ satisfy
the DCC and $S_i\bir S_{i+1}$ is an isomorphism of g-pairs near
the non-klt loci. If $a_i(G)=a(G,S_i,B_i,\M)$ is nondecreasing
in $i$ for every prime divisor $G$ over $S_0$, then for $i\gg0$
$$
 a_i(G)=a_{i+1}(G)\quad\text{for every prime divisor }G
 \text{ on } S_{i+1}.
$$
\end{lemma}
\begin{proof}
Only finitely many prime divisors $G$ over $S_0$ satisfy
\begin{equation}\label{eq:few}
 a_0(G)<1,\qquad
 c_{S_0}(G)\not\subseteq\Nklt(S_0,B_0,\M),
\end{equation}
where $c_{S_0}(G)$ is the center of $G$. Indeed, over the klt
locus we take a log resolution on which $\M$ descends.
We increase the coefficients of the crepant boundary to rational
numbers in $[0,1)$. For this klt pair each such $G$ still has log
discrepancy less than one. Hence there are only finitely many
such $G$ by \cite[Proposition~2.36]{KM}.

If $a_i(G)<a_{i+1}(G)$ for a prime divisor $G$ on $S_{i+1}$,
then
$$
 a_0(G)\leq a_i(G)<a_{i+1}(G)=1-\coeff_G B_{i+1}\leq1.
$$
Since the maps are isomorphisms of g-pairs near the non-klt
loci, $G$ satisfies \eqref{eq:few}. For a fixed $G$ the
coefficients $\coeff_G B_{i+1}$ at such indices decrease
strictly. The DCC proves the lemma.
\end{proof}

\begin{proposition}[Special termination along an lc center]\label{prop:special}
Let $V$ be an lc center of an lc pair $(X/Z,\Delta)$.
In a $(K_X+\Delta)$-MMP \eqref{eq:step} over $Z$, suppose each step
is an isomorphism at the generic point of the transform $V_i$.
For $i\gg0$ suppose $f_i^{-1}(C_i)\cap W=\emptyset$ for each lc center
$W$ of $(X_i,\Delta_i)$ properly contained in $V_i$. Let
$(S_i/Z,B_{S_i},\M)$ be as in Proposition~\ref{prop:comparison}. Then
\begin{enumerate}
\item For $i\gg0$, $u_i^+$ in \eqref{eq:induced} is small and
$B_{S_{i+1}}$ is the pushforward of $B_{S_i}$.
\item If for arbitrarily large $i$ some $\Q$-factorial dlt
modification of $(S_i/Z,B_{S_i},\M)$ has big boundary over $Z$,
then $f_i^{-1}(C_i)\cap V_i=\emptyset$ for $i\gg0$.
\end{enumerate}
\end{proposition}
\begin{proof}
(i) By Proposition~\ref{prop:comparison}(ii), the log discrepancies
are nondecreasing.
By Lemma~\ref{lem:adj}(i) and the hypothesis on smaller lc centers,
the non-klt locus on $S_i$ maps outside $C_i$ for $i\gg0$.
The same holds on $S_{i+1}$ since each lc place there is also an
lc place on $S_i$, with the same center on $T'_i$.
By normalization, $u_i$ and $u_i^+$ are isomorphisms over
$T_i\setminus C_i$. The g-pairs coincide there by
Proposition~\ref{prop:comparison}.

By Lemmas~\ref{lem:adj}(ii) and~\ref{lem:dcc}, for $i\gg0$ we have
$a_{i+1}(G)=a_i(G)$ for each prime divisor $G$ on $S_{i+1}$.
If $u_i^+$ contracted $G$, its image on $T'_i$ would map into
$C_i$ and its log discrepancy would increase strictly.
Hence $u_i^+$ is small and each prime divisor on $S_{i+1}$ has
a strict transform on $S_i$. Equality of log discrepancies shows
that $B_{S_{i+1}}$ is the pushforward of $B_{S_i}$.

(ii) By (i) we can apply Lemma~\ref{lem:avoid} to
\eqref{eq:induced} starting at a sufficiently large index with
big boundary on a dlt modification. The images of the exceptional
loci of $u_i$ and $u_i^+$ map into $C_i$, whose inverse image on $S_i$
is disjoint from the non-klt locus.
Hence both $u_i$ and $u_i^+$ are isomorphisms for $i\gg0$.
The boundaries then correspond and the moduli b-divisor is the
same. So $P_i=0$ and (ii) follows from \eqref{eq:base}.
\end{proof}

\begin{lemma}\label{lem:descent}
Let \eqref{eq:step} be an MMP step for a usual lc pair
$(X_i,\Delta_i)$ over $Z$. Then $\R$-Cartier divisors trivial on
the contracted ray descend to $T_i$. Pushforward preserves
$\R$- and $\Q$-Cartier divisors and induces a linear map
$N^1(X_i/Z)\to N^1(X_{i+1}/Z)$.
\end{lemma}
\begin{proof}
By \cite[Theorem~1.1(4)(iii)]{Fuj} a Cartier divisor of degree zero
on the contracted ray descends to $T_i$. The kernel of intersection
with a curve spanning the ray is defined over $\Q$, so this holds
for $\R$-Cartier divisors as well. Since
$K_{X_i}+\Delta_i$ is negative on the ray, any $\R$-Cartier divisor
is a sum of a pullback and a multiple of $K_{X_i}+\Delta_i$.
Both have $\R$-Cartier transforms. An integral $\R$-Cartier divisor
is $\Q$-Cartier. The map on numerical classes is well defined
because for $D_i\equiv_Z0$ we have $D_i=f_i^*L$ and
$D_{i+1}=(f_i^+)^*L$, where $L\equiv_Z0$ by the projection formula.
\end{proof}

\begin{lemma}\label{lem:choices}
In Theorem~\ref{thm:ample} let $\Delta=B+A$. We replace $A$ by a
general effective representative over $Z$ so that $(X,B+A)$ is lc
and $\Supp A$ contains no lc center. Let $X=X_0\bir\cdots\bir X_i$
be a finite sequence of steps of a $(K_X+\Delta)$-MMP over $Z$. Then
\begin{enumerate}
\item Any $\Q$-factorial dlt modification of $(X_i,\Delta_i)$
or of a g-pair on a finite cover of an lc center as in
\eqref{eq:adj} has big boundary over $Z$.
\item There are only finitely many $(K_{X_i}+\Delta_i)$-negative
extremal rays over $Z$.
\end{enumerate}
\end{lemma}
\begin{proof}
By Lemmas~\ref{lem:graph} and~\ref{lem:descent}, $A_i$ is $\R$-Cartier and
$X_i\bir X$ is an isomorphism at the generic points of all lc centers.
Let $M_i$ be a general very ample divisor on $X_i$. Take a high-degree
hypersurface section $H$ of $X$ containing its strict transform but avoiding
these points. For $0<e\ll1$, $A-eH$ is ample over $Z$. For general
$0\leq P\sim_{\R,Z}A-eH$ we have
$$
 A_i\sim_{\R,Z}L_i+F_i,\qquad L_i=eM_i,\qquad F_i=P_i+e(H_i-M_i)\geq0 ,
$$
and $\Supp(A_i+F_i)$ contains no lc center (cf.\ \cite[Definition~4.6]{Hu25}).

(i) In particular $A_i$ and its restriction to any lc center $V$
are big over $Z$. On a dlt modification of $(X_i,\Delta_i)$ the
boundary dominates the pullback of $A_i$. For $\rho\colon S\to V$ as in \eqref{eq:adj}
and a dlt modification $h\colon(S'/Z,\Psi,\M)\to(S/Z,B_S,\M)$,
we have
$$
 B_S\geq\rho^*(A_i|_V),\qquad \Psi\geq h^*\rho^*(A_i|_V)
$$
by Lemma~\ref{lem:adj}(iii) and (i). Indeed, each $h$-exceptional
prime divisor maps to an lc center on $X_i$. Since $\rho h$ is
generically finite, $\Psi$ is big over $Z$.

(ii) For $0<t\ll1$ let $\Theta=\Delta_i-tA_i+tF_i$. Since
$\Supp F_i$ contains no lc center, $(X_i,\Theta)$ is lc. Now
$$
 K_{X_i}+\Delta_i\sim_{\R,Z}K_{X_i}+\Theta+tL_i,
$$
so (ii) follows from \cite[Theorem~1.1(3)]{Fuj}.

Each ray determines its contraction, and in the birational case
$X_{i+1}$ is the unique log canonical model of $(X_i,\Delta_i)$
over $T_i$.
\end{proof}

\begin{proof}[Proof of Theorem~\ref{thm:ample}]
Suppose that \eqref{eq:step} is an infinite $(K_X+\Delta)$-MMP
over $Z$. We replace $A$ by a general effective representative
as above. By Lemma~\ref{lem:graph}, each lc center on $X_{i+1}$
is the strict transform of one on $X_i$. As $X$
has finitely many lc centers, for $i\gg0$ all lc centers on $X_i$
come from centers $V$ as in Section~\ref{sec:centers}.

We prove by induction on $\dim V$ that $f_i^{-1}C_i$ is disjoint
from $V_i$ for $i\gg0$. For a point this follows from the assumption
at the generic point. In positive dimension the steps eventually
avoid all smaller lc centers in the transform, so we can apply
Proposition~\ref{prop:special}(ii) by Lemma~\ref{lem:choices}(i).
For $i\gg0$ the steps avoid the non-klt locus. By
Lemma~\ref{lem:choices}(i) we can apply Lemma~\ref{lem:avoid}
to this tail, a contradiction.

By Lemma~\ref{lem:choices}(ii), only finitely many extremal contractions
from $X_i$ can occur next, including those of fiber type. Since every MMP
terminates, only finitely many sequences occur. We take $N$ to be
their maximum length.
\end{proof}

\begin{proof}[Proof of Corollary~\ref{cor:scaling} and Theorem~\ref{thm:compact}]
\leavevmode\par
\smallskip
\noindent\textit{Step 1. Termination for a fixed scaling class.}
Suppose an MMP with scaling of a fixed $A$ is infinite. Replacing $A$
by a general effective representative of $cA$ over $Z$ for
$c\gg1$ divides all scaling numbers by $c$. We can thus assume
that $(X,B+A)$ is lc and $K_X+B+A$ is nef over $Z$.

For the transforms $B_i,A_i$ on $X_i$ let
$$
 \lambda_i=\inf\{t\geq0\mid K_{X_i}+B_i+tA_i\text{ is nef over }Z\},
 \qquad \lambda=\lim_i\lambda_i .
$$
Suppose that $\lambda=0$. Then $K_X+B$ is pseudo-effective
over $Z$. Hence $(X,B)$ has a log minimal model over $Z$
by \cite[Theorem~1.1]{HJL} and \cite[Corollary~3.7]{Bir12}.
Since $\lambda_i>\lambda$ for every $i$, the MMP terminates
by \cite[Theorem~1.9(iii)]{Bir12}, a contradiction.
Thus $\lambda>0$.

For $0<\delta<\lambda$, the same sequence is a
$(K_X+B+\delta A)$-MMP over $Z$, contrary to
Theorem~\ref{thm:ample}.

\smallskip
\noindent\textit{Step 2. Polyhedral decomposition and the uniform bound.}
We now vary the scaling class. By compactness we can enclose
$\mathcal H$ in a polytope $P\subset\operatorname{Amp}(X/Z)$.
It therefore suffices to prove the theorem for $P$.

Let $X=X_0\bir\cdots\bir X_i$ be an initial segment of a
$(K_X+B)$-MMP over $Z$ with some scaling class $\alpha_0\in P$.
Suppose $D_i=K_{X_i}+B_i$ is not nef over $Z$.
By Lemma~\ref{lem:descent}, $[A_i]$ depends linearly on $[A]$.
By compactness of $P$ and closedness of the nef cone, there is
$\delta>0$ such that $D_i+tA_i$ is not nef over $Z$ for any
$[A]\in P$ and $0\leq t\leq\delta$.

Let $A^{(j)}$ be general effective representatives of the vertices
of $P$. For $\delta$ sufficiently small the pairs $(X,B+\delta A^{(j)})$
are lc. By openness of relative ampleness on both sides of each step,
the given steps still form an MMP for each pair, without scaling.
By Lemma~\ref{lem:choices}(ii), the set $\mathcal R$ of $D_i$-negative
extremal rays over $Z$ that are negative for some $D_i+\delta A_i^{(j)}$
is finite, including rays of fiber type.

For each scaling class $[A]\in P$ admitting the initial segment, $D_i+\tau A_i$ is nef
over $Z$ for some $\tau>\delta$.
If $i=0$, we take $\tau\gg0$ since $A$ is ample over $Z$.
If $i>0$, we take $\tau=\lambda_{i-1}(A)$. Then
$D_{i-1}+\tau A_{i-1}$ is nef over $Z$ and trivial on the ray
contracted by $f_{i-1}$. By Lemma~\ref{lem:descent},
$D_{i-1}+\tau A_{i-1}$ and $D_i+\tau A_i$ are pullbacks of the
same divisor on $T_{i-1}$.

On each extremal ray outside
$\mathcal R$, either $D_i$ or all the $D_i+\delta A_i^{(j)}$ are
nonnegative. By convexity $D_i+tA_i$ is nonnegative on these rays
for $\delta\leq t\leq\tau$. Hence
$$
 \frac{1}{\lambda_i(A)}=\min_{R\in\mathcal R}u_R(A),
 \qquad u_R(A)=\frac{A_i\cdot R}{-D_i\cdot R}.
$$
For such $[A]$, a ray $R\in\mathcal R$ can be contracted next if and
only if $u_R(A)\leq u_{R'}(A)$ for all $R'\in\mathcal R$. By induction
the classes admitting each initial segment form a closed polytope.

Each ray determines its contraction and, in the birational case,
the next model. Hence only finitely many contractions can follow
each initial segment.
Infinitely many sequences would yield an infinite sequence whose
finite initial segments all occur. By compactness, their nested
polytopes have a common scaling class, contrary to Step~1.
This proves Theorem~\ref{thm:compact}(i).

The hyperplanes $u_R=u_{R'}$ for distinct forms, taken over all
initial segments, cut $P$ into cells on whose relative interiors
$\Sigma(\alpha)$ is constant, proving (ii). For a $\Q$-boundary $B$,
these hyperplanes are rational by Lemma~\ref{lem:descent} since each
ray is spanned by a curve.

For Corollary~\ref{cor:scaling} we take $\mathcal H=\{[A]\}$ and
let $N$ be the maximum number of birational steps among these
finitely many sequences.
\end{proof}

\section{Relative termination for klt pairs}\label{sec:klt}

J.~Han, J.~Liu and Z.~Zhuang \cite[Theorem~3.9]{HLZ} proved the bound in
Proposition~\ref{prop:klt}(i) in dimension at most four, and in
dimension five when $K_X+\Delta$ is pseudo-effective over $Z$.

\subsection*{Linear systems and Cartier indices}
For the relative case, we adapt K.~Hashizume's argument
\cite[Definition~5.1 and Theorem~7.1]{Hash}. Over a quasi-projective
base, a complete $\R$-linear system may lack a uniform klt bound.
We use powers of finite-dimensional linear series.

Let $X$ be a normal variety and $D$ an effective Weil divisor on $X$.
For a finite-dimensional subspace
$V\subseteq H^0(X,\cO_X(D))\subset\C(X)$ containing $1$,
let $V^m$ be the span of products of $m$ elements of $V$. We write
$$
 \mathcal G(D,V)=
 \left\{D+\frac1m\divi_X(s)\ \middle|\ m\geq1,\ 0\ne s\in V^m\right\}.
$$

\begin{lemma}\label{lem:series}
Let $(X,B)$ be a klt pair of dimension $n>0$ with $X$
$\Q$-factorial. Let $D,V$ be as above. Then the following hold.
\begin{enumerate}
\item There is a $c>0$ such that $(X,B+cG)$ is klt for all
$G\in\mathcal G(D,V)$.
\item If $V$ contains $n$ algebraically independent functions
and there is a real number $c\in(0,1]$ such that $(X,cG)$ is klt
for all $G\in\mathcal G(D,V)$, then $IE$ is Cartier for any Weil
divisor $E$ on $X$, where $I=\fl{n^n/c^n}!$.
\end{enumerate}
\end{lemma}
\begin{proof}
(i) On a log resolution $p\colon U\to X$ we write
$K_U+B_U=p^*(K_X+B)$. On a smooth projective compactification
$\bar U$ we extend $p^*D$ to a $\Q$-divisor $\bar D$. By increasing
the coefficients along $\bar U\setminus U$ we can assume that
$\bar D+\divi_{\bar U}(s)\geq0$ for each element $s$ of a basis
of $V$. Hence for $G\in\mathcal G(D,V)$,
$$
 \bar G=\bar D+\frac1m\divi_{\bar U}(s)\geq0,\qquad
 \bar G|_U=p^*G .
$$
For a very ample divisor $H$ on $\bar U$ and $u\in U$ we have
$\operatorname{mult}_u p^*G\leq\bar D\cdot H^{n-1}$.
Take $\delta>0$ such that the coefficients of $B_U$ are at most
$1-\delta$. By \cite[Lemma~2.7]{HQZ} we can take any
$0<c<\delta/(1+\bar D\cdot H^{n-1})$.

(ii) Let $x\in X$ be a closed point. For sufficiently large and
divisible $m$, a local trivialization of $\cO_X(mD)$ embeds
$V^m$ into $\cO_{X,x}$. Since $1\in V$, the monomials of degree
at most $m$ in the $n$ algebraically independent functions in $V$
give $\dim V^m\geq\binom{m+n}{n}\geq m^n/n!$.

By J.~Han, L.~Qi and Z.~Zhuang \cite[Lemma~3.4]{HQZ} for $(X,0)$
with $c_0=1$ and $0<c_1<1$, some nonzero $s\in V^m$ has image
$g_s$ satisfying
$$
 c\leq m\operatorname{lct}_x(X,0;\divi(g_s))
 \leq \left(\frac{\widehat{\vol}(x,X)}{c_1}\right)^{1/n}.
$$
The lower bound follows from $\divi(g_s)=mG$ near $x$ for
$G=D+\frac1m\divi_X(s)$ and the klt condition on $(X,cG)$.
Letting $c_1$ tend to $1$, we obtain $\widehat{\vol}(x,X)\geq c^n$.
By C.~Xu and Z.~Zhuang \cite[Corollary~1.4]{XZ} applied to the
local index cover, the Cartier index of $E$ at $x$ is at most
$n^n/c^n$ \cite[Theorem~2.4]{HQZ}. This proves (ii).
\end{proof}

\subsection*{Setup}\label{setup:klt}
Until the end of Proposition~\ref{prop:marks}, we fix a triple
$(X/Z,B,\mathcal F)$ as follows.
\begin{enumerate}
\item $X\to Z$ is projective, $X$ is normal and $\Q$-factorial, and
$\dim X=n>0$. The $\Q$-boundary $B$ on $X$ satisfies $B\geq\sum_{j=1}^r b_jH_j$,
where $r\geq1$ and $b_j>0$. Each $H_j$ is an effective Cartier
divisor on $X$ and is very ample over $\C$. Their classes span
$N^1(X/Z)$.
\item $\mathcal F$ consists of isomorphisms in codimension one
$X\bir Y$ over $Z$ and contains $\operatorname{id}_X$. Each $Y$ is
normal, $\Q$-factorial and projective over $Z$. Subscripts denote
transforms. The collection $\mathcal F$ satisfies the following uniform klt bound.
\begin{enumerate}[label=(\textdagger),ref=\textdagger,format=\color{eqbrown},leftmargin=*,nosep]
\item\label{eq:uniform}
\begin{minipage}[c]{\linewidth}\strut
For every effective Weil divisor $D$ on $X$ and every
finite-dimensional subspace $V\subseteq H^0(X,\cO_X(D))$ containing
$1$, there is a constant $c=c(D,V)>0$ such that
\begin{equation*}
 (Y,B_Y+cG_Y)\text{ is klt for all }(X\bir Y)\in\mathcal F
 \text{ and all }G\in\mathcal G(D,V).
\end{equation*}
\end{minipage}
\end{enumerate}
\end{enumerate}

\subsection*{Negative extremal rays}
For each $(X\bir Y)\in\mathcal F$, let $W$ be the model after any
finite sequence of birational steps of a $(K_Y+B_Y)$-MMP over $Z$.
We allow $W=Y$ and \hyperref[def:marked]{mark} $W$ by $X\bir Y\bir W$. The negative
extremal rays on these models define finitely many linear functions
on $N^1(X/Z)$, and the uniform klt bound extends from $Y$ to $W$.

Pushforward induces a surjection $N^1(X/Z)\to N^1(W/Z)$. Indeed, for
$E\equiv_Z0$ and a common resolution $p,q$, the difference
$p^*E-q^*E_W$ is $q$-exceptional and numerically trivial over $W$,
hence zero. For surjectivity we take strict transforms.

For each $(K_W+B_W)$-negative extremal ray $R$ over $Z$, let $C$
be an integral curve of least degree on $R$ with respect to an
ample Cartier divisor. Following K.~Hashizume \cite[Definition~2.12]{Hash},
we denote by $\mathcal S$ the set of functions
$$
 \zeta_{W,R}\colon N^1(X/Z)\to\R,\qquad E\mapsto E_W\cdot C .
$$

\begin{lemma}\label{lem:rays}
In the \hyperref[setup:klt]{Setup}, the following hold.
\begin{enumerate}
\item For some integer $I>0$, $IE$ is Cartier for all $W$ and
all Weil divisors $E$ on $W$.
\item The set $\mathcal S$ of functions $\zeta_{W,R}$ is finite.
\item For each $(D,V)$, some $c>0$ makes $(W,B_W+cG_W)$ klt
for all $W$ and $G\in\mathcal G(D,V)$.
\end{enumerate}
\end{lemma}
\begin{proof}
\enlargethispage*{5pt}
(i) There are sections $1,s_1,\ldots,s_N\in H^0(X,\cO_X(H_1))$ that
define a locally closed immersion $X\to\mathbb P^N_\C$. We take $D=H_1$ and
$V=\langle 1,s_1,\ldots,s_N\rangle_\C$.
By \eqref{eq:uniform} we can fix $0<c<b_1$ such that
$(Y,B_Y-cH_{1,Y}+cG_Y)$ is klt for all $Y,G$.
Since $G\sim_\Q H_1$, the steps from $Y$ to $W$ also form
an MMP for this pair. Hence
$(W,cG_W)$ is klt. We have
$$
 G_W=H_{1,W}+\frac1m\divi_W(s)\geq0
 \qquad(0\ne s\in V^m).
$$
The functions in $V$ generate $\C(X)=\C(W)$, so
Lemma~\ref{lem:series}(ii) yields a common integer $I$.

(ii) Let $q>0$ be an integer such that $qB$ is integral. Then
$qI(K_W+B_W)$ is Cartier, so for $\eta=1/(qI)$ we have
\begin{equation}\label{eq:gap}
 \zeta(K_X+B)\leq-\eta\qquad(\zeta\in\mathcal S).
\end{equation}
If $H_{j,W}\cdot C>0$, the ray is negative for
$K_W+B_W-b_jH_{j,W}$. The pair $(W,B_W-b_jH_{j,W})$ is klt.
By the length of extremal rays and the minimality of the degree
of $C$, we have $b_jH_{j,W}\cdot C\leq2n$.
The same bound holds if $H_{j,W}\cdot C\leq0$.

By \eqref{eq:uniform} for $D=H_j$ and $V=\C\cdot1$, we take
$t_j>0$ such that $(Y,B_Y+t_jH_{j,Y})$ is klt for all $Y$ and
$2nt_j/b_j<\eta$. By \eqref{eq:gap}, the perturbed adjoint divisor
is negative on the ray of each step of $Y\bir W$.
By Lemma~\ref{lem:descent}, the two adjoint divisors are positively
proportional over each flipping contraction on both sides. Hence
the same steps form an MMP for $(Y,B_Y+t_jH_{j,Y})$.
By the length of extremal rays for $(W,B_W+t_jH_{j,W})$, we obtain
$$
 -2n/t_j\leq H_{j,W}\cdot C\leq 2n/b_j,\qquad
 IH_{j,W}\cdot C\in\mathbb Z .
$$
Since the $H_j$ span $N^1(X/Z)$, the set $\mathcal S$ is finite.

(iii) We decrease $c$ in \eqref{eq:uniform} so that
$c|\zeta(D)|<\eta$ for all $\zeta\in\mathcal S$. By
$G\sim_\Q D$ and \eqref{eq:gap}, each step is still negative
after adding $cG_Y$ to the boundary. This proves (iii).
\end{proof}

\subsection*{Bases of Mori fiber spaces}
To prove finiteness of \hyperref[def:marked]{marked Mori fiber spaces}
by induction on dimension, we verify the uniform klt bound on their
bases with zero boundary. For $W_0,W$ as in Lemma~\ref{lem:rays}, let
$h_0\colon W_0\to T_0$ and $h\colon W\to T$ be Mori fiber spaces
over $Z$ for $(W_0,B_{W_0})$ and $(W,B_W)$.
Let $R_0$ and $R$ be their extremal rays.
The maps $h_0$ and $h$ belong to the same class if and only if
the markings induce an isomorphism in codimension one
$\phi\colon W_0\bir W$ and $\zeta_{W_0,R_0}=\zeta_{W,R}$.

Since the markings extract no divisors, the first condition means
that they contract the same prime divisors on $X$. Curves covering
the exceptional divisor of a divisorial step show that its transform
on $X$ is the unique prime divisor where the function of the step
is negative. By Lemma~\ref{lem:rays}(ii), only finitely many such
divisors occur, so there are finitely many classes.

\begin{lemma}\label{lem:bases}
Suppose $h_0$ and $h$ belong to the same class. Then the following hold.
\begin{enumerate}
\item The map $\phi$ descends to an isomorphism in codimension one
$\theta\colon T_0\bir T$ over $Z$. For any $\Q$-divisor $E$ on $T_0$,
$$
 \phi_*h_0^*E=h^*\theta_*E .
$$
\item For fixed $h_0$ and each $(D,V)$ on $T_0$, there is a $c>0$
such that $(T,c\theta_*G)$ is klt for all $h$ in the class and
all $G\in\mathcal G(D,V)$.
\end{enumerate}
\end{lemma}
\begin{proof}
(i) A prime divisor on $W$ is vertical over $T$ if and only if
its degree on $R$ is zero. Since $h_0$ and $h$ have the same
function in $\mathcal S$, vertical prime divisors correspond under $\phi$.
For $f\in\C(T_0)^*$, every prime component of $\divi_W(f)$ is vertical
over $T$. Hence $f$ has no zeros or poles on the normal projective
generic fiber of $h$ and belongs to $\C(T)$. By symmetry
$\C(T_0)=\C(T)$ inside $\C(X)$. This defines $\theta$.

Since $h_0$ and $h$ are Mori fiber spaces with $\Q$-factorial total
spaces, their bases are $\Q$-factorial and each vertical prime divisor
maps onto a prime divisor. As $h\circ\phi=\theta\circ h_0$, neither
$\theta$ nor its inverse contracts a divisor. Hence $\theta$ is an
isomorphism in codimension one. For each codimension-one point
$w\in W$, the maps $\phi^{-1}$ and $\theta^{-1}$ are isomorphisms
near $w$ and $h(w)$, respectively. The pullback formula follows
by commutativity. This proves (i).

(ii) For $D,V$ on $T_0$ we can assume
$D$ Cartier by replacing $D,V,s$ by $aD,V^a,s^a$ for a suitable
positive integer $a$. Let $p\colon U\to X$ and $q\colon U\to W_0$
be a common resolution. For $G\in\mathcal G(D,V)$ we have
$$
 D_X=p_*q^*h_0^*D,\qquad
 G_X=p_*q^*h_0^*G=D_X+\frac1m\divi_X(s).
$$
In particular $V\subset H^0(X,\cO_X(D_X))$. The transform of
$G_X$ on $W_0$ is $h_0^*G$ since $W_0\bir X$ contracts no divisors.
By (i) and Lemma~\ref{lem:rays}(iii),
$$
 (W,B_W+c h^*\theta_*G)
$$
is klt for some $c>0$ independent of $h,G$.

Since $-(K_W+B_W)$ is ample over $T$, we can add a general
effective $P\sim_{\R,T}-(K_W+B_W)$ keeping the pair klt.
The boundary is effective and $h_*\cO_W=\cO_T$, so the rank one
condition holds. Apply the canonical
bundle formula \cite[Theorem~3.10]{Hu20} to
$h\colon(W,B_W+c h^*\theta_*G+P)\to T$.
The thresholds on all birational models of $T$ are positive, so
$(T/Z,B_T,\M)$ is klt. Over the generic point of a prime
divisor $F$ on $T$, the multiplicities of $h^*F$ are positive
integers. Thus the threshold is at most
$1-c\coeff_F(\theta_*G)$ and $B_T\geq c\theta_*G$.
On any model $\mu\colon T'\to T$ where $\M$ descends,
$\mu^*M_T-M_{T'}\geq0$ by the negativity lemma.
Hence $(T,B_T)$ is klt and so is $(T,c\theta_*G)$.
\end{proof}

\subsection*{Finiteness of marked models}
The following proposition is the main step in this section.
From each $W$ in Lemma~\ref{lem:rays} we can reach a minimal model
or the total space of a Mori fiber space in at most $|\mathcal S|$
birational steps. We use \cite{BCHM} for finiteness of marked
minimal models and induction on the bases for finiteness of marked
Mori fiber spaces. Each reverse step has only finitely many choices,
so only finitely many marked models $W$ occur. In particular, taking
$W=Y$ shows that $\mathcal F$ is finite up to marked isomorphism.

\begin{proposition}\label{prop:marks}
Let $(X/Z,B,\mathcal F)$ be as in the \hyperref[setup:klt]{Setup}.
Let $X\bir Y$ vary in $\mathcal F$ and $Y\bir W$ range over the maps
induced by finite sequences of birational steps of a $(K_Y+B_Y)$-MMP
over $Z$, allowing $W=Y$ for the empty sequence.
Then the composites $X\bir W$ define only finitely many marked models
up to isomorphism (see the \hyperref[def:marked]{definition} before
Theorem~\ref{thm:vary}).
\end{proposition}
\begin{proof}
We argue by induction on $\dim X$.

\smallskip
\noindent\textit{Step 1. An MMP of bounded length from $W$.}
Following \cite[Proposition~6.6]{Hash}, we take a general class
$A\in N^1(X/Z)$ such that $A_W$ is ample over $Z$. By avoiding
finitely many proper hyperplanes, we can assume that if
\begin{equation}\label{eq:proportional}
 \zeta(K_X+B+tA)=\zeta'(K_X+B+tA)=0
\end{equation}
for some $t>0$ and $\zeta,\zeta'\in\mathcal S$, then $\zeta$ and
$\zeta'$ are positively proportional.

We run an MMP from $W$ over $Z$ with scaling of $A_W$. Let $W_i$
be the model after $i$ birational steps, $R_i$ the ray contracted
next, and $\zeta_i=\zeta_{W_i,R_i}\in\mathcal S$. By the definition
of the scaling number $\lambda_i$, we have
$\zeta_i(K_X+B+\lambda_i A)=0$ and hence $\zeta_i(A)>0$.

If the scaling numbers strictly decrease, the functions $\zeta_i$
are pairwise distinct. Indeed, for $i<j$ we have $\zeta_j(A)>0$ and
$$
 \zeta_i(K_X+B+\lambda_i A)=0<
 \zeta_j(K_X+B+\lambda_i A)=(\lambda_i-\lambda_j)\zeta_j(A).
$$
We then reach a minimal model or a Mori fiber space in at most
$|\mathcal S|$ birational steps.

We prove that $\lambda_i>\lambda_{i+1}$ for consecutive steps.
The transform of
$K_{W_i}+B_{W_i}+\lambda_i A_{W_i}$ on $W_{i+1}$ is nef over $Z$,
so $\lambda_i\geq\lambda_{i+1}$. If $\lambda_i=\lambda_{i+1}$, then
$\zeta_i$ and $\zeta_{i+1}$ are positively proportional by
\eqref{eq:proportional}.
If $W_i\to W_{i+1}$ contracts a divisor, its strict transform $F$
on $X$ satisfies $\zeta_i(F)<0=\zeta_{i+1}(F)$. For a flip, let $H$
be the strict transform on $X$ of a divisor ample over $Z$ on
$W_{i+1}$. Then $\zeta_i(H)<0<\zeta_{i+1}(H)$. Both cases exclude equality.

\smallskip
\noindent\textit{Step 2. Finiteness of minimal models and Mori fiber spaces.}
Suppose $K_W+B_W$ is nef over $Z$. On a common resolution of
$X,Y,W$ with projections $p,r,q$, let
$$
 E=p^*(K_X+B)-q^*(K_W+B_W).
$$
Since $X\bir Y$ is an isomorphism in codimension one,
$$
 p_*E=p_*\bigl(r^*(K_Y+B_Y)-q^*(K_W+B_W)\bigr)\geq0 .
$$
Moreover $-E$ is nef over $X$, so $E\geq0$. As $E$ is
$q$-exceptional, $W$ is a weak lc model of $(X,B)$ over $Z$.
Since $(X,B)$ is klt and $B$ is big over $Z$, there are only finitely
many such marked models by
\cite[Theorem~E and Lemmas~3.6.8 and~3.7.3]{BCHM}.

For Mori fiber spaces, we fix $h_0$ in each class of
Lemma~\ref{lem:bases}.
If $\dim T_0>0$, let $A_j$ be effective very ample Cartier
divisors spanning $N^1(T_0/Z)$. By Lemma~\ref{lem:bases}(ii)
with $D=\sum A_j$ and $V=\C$, we can take a small $\alpha\in\Q_{>0}$ such that
$(T,2\alpha\theta_*\sum A_j)$ is klt for all $\theta$.
For any $D,V$ on $T_0$, we similarly take $c>0$ such that
$(T,c\theta_*G)$ is klt for all $\theta,G$. By convexity
$(T,\alpha\theta_*\sum A_j+\frac c2\theta_*G)$ is klt.
Hence \eqref{eq:uniform} holds on $T_0$ for the boundary
$\alpha\sum A_j$.
By induction, already for sequences of length zero, there are
only finitely many marked bases. This also holds if $T_0$ is a point.

Over a fixed marked base the map between any two total spaces
is an isomorphism in codimension one and $-(K_W+B_W)$ is relatively
ample on each.
The map is an isomorphism.

\smallskip
\noindent\textit{Step 3. Finitely many possibilities for a reverse step.}
As in \cite[Lemmas~6.1 and~6.3]{Hash}, we fix a marked model
$W^+$ and the function $\zeta$ of a step $W\bir W^+$.
For a divisorial contraction the unique prime divisor on $X$
where $\zeta$ is negative determines the exceptional valuation.
Hence any two possibilities for $W$ are isomorphic in codimension
one over $W^+$. The negatives of the log canonical divisors are
ample over $W^+$, so the two models are isomorphic.

For a flip $W\to S\leftarrow W^+$ the image of $\ker\zeta$
in $N^1(W^+/Z)$ is the hyperplane of classes trivial over $S$.
Indeed, triviality over $S$ is preserved in both directions
and pushforward from $X$ is surjective. Hence $\zeta$ determines
the contracted ray on $W^+$ and the contraction $W^+\to S$.
Relative ampleness of $-(K_W+B_W)$ over $S$ again determines
$W$ up to isomorphism compatible with the marking.

Since $\mathcal S$ is finite, only finitely many marked models $W$
admit a step $W\bir W^+$ for a fixed marked model $W^+$.
By Step~1, we recover all $W$ by reversing at most $|\mathcal S|$
steps from the finitely many models in Step~2.
\end{proof}

\subsection*{Varying the klt boundary}
For models reached by flips, we apply Proposition~\ref{prop:marks}
with a fixed $\Q$-boundary and $W=Y$. In Section~\ref{sec:vary}
we use both conclusions of Proposition~\ref{prop:klt}(ii).

\begin{proposition}\label{prop:klt}
\begin{enumerate}
\item Let $(X,\Delta)$ be a klt pair and $X\to Z$ a projective morphism.
Suppose that $K_X+\Delta$ is big over $Z$ or that $\Delta$ is big
over $Z$. Then there is an integer $N$, depending only on
$(X,\Delta)$ and $X\to Z$, such that any $(K_X+\Delta)$-MMP over $Z$
terminates after at most $N$ steps.

\item Let $X$ be a normal $\Q$-factorial variety projective over $Z$.
Let $\mathcal P$ be a polytope of $\R$-boundaries on $X$.
Suppose that for each $\Delta\in\mathcal P$, the pair $(X,\Delta)$
is klt and $\Delta$ is big over $Z$.
Then only finitely many marked models are reached by
$(K_X+\Delta)$-MMPs over $Z$ for $\Delta\in\mathcal P$.
Moreover, on each such model $Y$, only finitely many
$(K_Y+\Delta_Y)$-nonpositive extremal rays over $Z$ occur as
$\Delta$ varies among the boundaries whose MMPs reach $Y$.
\end{enumerate}
\end{proposition}
\begin{proof}
We prove (ii) by induction on $\rho(X/Z)$. The case $\rho(X/Z)=0$ is clear.

\smallskip
\noindent\textit{Step 1. Models reached using only flips.}
Let $H$ be a sum of effective very ample Cartier divisors
spanning $N^1(X/Z)$. For each vertex $\Delta_i$ write
$\Delta_i\sim_{\R,Z} E_i+c_iH$ with $E_i\geq0$ and $c_i>0$.
Replacing $\Delta_i$ by the klt boundary $(1-t_i)\Delta_i+t_i(E_i+c_iH)$
for $0<t_i\ll1$ preserves the MMPs and the degrees on their rays.
Thus $\Delta\geq2aH$ on the new $\mathcal P$ for some $a\in\Q_{>0}$. Let
$\mathcal F=\{\operatorname{id}_X\}\cup\bigcup_{\Delta\in\mathcal P}
\{\varphi\colon X\bir Y\mid\varphi\text{ is a composite of finitely many }
(K_X+\Delta)\text{-flips over }Z\}$.

For $D,V$ on $X$ we write $aH\sim_{\R,Z}cD+F$ with $c>0$ and $F\geq0$.
For $0<v\ll1$, $(X,\Delta+vF)$ is klt at each vertex.
By Lemma~\ref{lem:series}(i) and convexity, for $0<t\ll v$ we have
$$
 \Delta'=\Delta-taH+t(F+cG)\sim_{\R,Z}\Delta,\qquad
 (X,\Delta')\text{ is klt}
$$
for all $\Delta\in\mathcal P$ and $G\in\mathcal G(D,V)$.
The same flips form an MMP for $\Delta'$, so $(Y,\Delta'_Y)$ is klt.
Since $\Delta'_Y\geq aH_Y+tcG_Y$, \eqref{eq:uniform} holds for $aH$.
By Proposition~\ref{prop:marks} with $W=Y$, $\mathcal F$ is finite
up to marked isomorphism.

\smallskip
\noindent\textit{Step 2. Finiteness of nonpositive extremal rays.}
For each $(X\bir Y)\in\mathcal F$ let
$$
 \mathcal P_Y=\{\Delta\in\mathcal P\mid
 p^*(K_X+\Delta)-q^*(K_Y+\Delta_Y)\geq0\},
$$
where $p,q$ give a common resolution. If flips for $\Delta$ reach $Y$, then $\Delta\in\mathcal P_Y$.
For each $\Delta\in\mathcal P_Y$, $(Y,\Delta_Y)$ is klt by the inequality and $\Delta_Y$ is big over $Z$ since flips preserve bigness.

If an extremal ray $R$ satisfies $(K_Y+\Delta_Y)\cdot R\leq0$ for
some $\Delta\in\mathcal P_Y$, it does so at a vertex by linearity.
At each vertex we write
$\Delta_Y\sim_{\R,Z}\Gamma+A$ with $(Y,\Gamma)$ klt and $A$ ample
over $Z$. Such rays are negative for $K_Y+\Gamma+A/2$,
hence finite in number by \cite[Theorem~1.1(3)]{Fuj}.

\smallskip
\noindent\textit{Step 3. Induction on the relative Picard number.}
After any initial sequence of flips, a further flip still leads to a
marking in $\mathcal F$.
A contraction of fiber type ends the MMP.
By Steps~1 and~2 only finitely many first divisorial contractions
$f\colon Y\to Y'$ can occur.

For each such $f$ with ray $R$, we intersect $\mathcal P_Y$ with
the closed half-space $(K_Y+\Delta_Y)\cdot R\leq0$.
For every $\Delta$ in the intersection we push $\Delta_Y$ forward to $Y'$.
If $f$ occurs for $\Delta$, then $\Delta\in\mathcal P_Y$ and
$(K_Y+\Delta_Y)\cdot R<0$.
The MMP thus continues on $Y'$
for a boundary in the polytope
$$
 \{f_*\Delta_Y\mid\Delta\in\mathcal P_Y,\ (K_Y+\Delta_Y)\cdot R\leq0\}.
$$
These boundaries are big over $Z$. By the negativity lemma the pairs
on $Y'$ are klt. Since $Y'$ is $\Q$-factorial and
$\rho(Y'/Z)=\rho(X/Z)-1$, both assertions follow by induction.

(i) We take a small
$\Q$-factorialization $h\colon X'\to X$ and write $\Delta_{X'}$ for the
strict transform. By Lemma~\ref{lem:lift}, each nontrivial step
lifts to at least one step from $X'$ or a subsequent model.
If $\Delta_{X'}$ is big over $Z$, we use the singleton
$\mathcal P=\{\Delta_{X'}\}$. Otherwise $K_{X'}+\Delta_{X'}$ is big over $Z$.
We take $0\leq E\sim_{\R,Z}K_{X'}+\Delta_{X'}$. For $0<t\ll1$,
$(X',\Delta_{X'}+tE)$ is klt and its boundary is big over $Z$. As
$$
 K_{X'}+\Delta_{X'}+tE\sim_{\R,Z}(1+t)(K_{X'}+\Delta_{X'}),
$$
we can use $\mathcal P=\{\Delta_{X'}+tE\}$ for the same MMPs.
By Lemma~\ref{lem:graph} a log discrepancy increases strictly
at each step and none decreases. Hence no marking recurs, and
by (ii) the number of marked models bounds the lengths of the lifted
MMPs and hence those on $X$.
\end{proof}

\section{Uniform termination for varying boundaries}\label{sec:vary}

In Theorem~\ref{thm:vary}, the class $[K_X+B]$ belongs to $\mathcal C_X$
if any of $-K_X$, $B$, $K_X+B$ or $-(K_X+B)$ is big. Indeed,
$$
 -K_X+s(K_X+B)=B+(s-1)(K_X+B),
$$
and it suffices to consider $s=0,1,2$.

\begin{theorem}\label{thm:relative-vary}
Let $X\to Z$ be a projective morphism of normal varieties. Let
$\mathcal K$ be a compact subset of the open double cone
$$
 \mathcal C_{X/Z}=\{[D]\in N^1(X/Z)\mid -K_X+sD
           \text{ is big over }Z\text{ for some }s\in\R\},
$$
where $D$ ranges over $\R$-Cartier divisors. Suppose that every
$\alpha\in\mathcal K$ is the class of $K_X+B$
for some klt pair $(X,B)$. Then for all klt pairs $(X,B)$ with
$[K_X+B]\in\mathcal K$ the $(K_X+B)$-MMPs over $Z$ have uniformly
bounded length and only finitely many marked models and marked
Mori fiber spaces occur.
\end{theorem}

\begin{proof}[Proof of Theorem~\ref{thm:relative-vary} and parts (i) and (ii)
of Theorem~\ref{thm:vary}]
In Theorem~\ref{thm:vary} we take $Z$ to be a point. We can assume
that the family is nonempty. Then $X$ is of klt type, so we fix a
small $\Q$-factorialization $h\colon X'\to X$ and write $B_{X'}$
for the strict transform of $B$.

\smallskip
\noindent\textit{Step 1. A rational polytope of numerical classes.}
Let $\mathcal U_{X/Z}$ consist of the positive multiples of klt
adjoint classes in $\mathcal C_{X/Z}$. Over a point this is
$\mathcal U_X$. We first show that $\mathcal U_{X/Z}$ is open
and convex and contains the closure of the given adjoint classes.

For $(X,B)$ klt with $[K_X+B]\in\mathcal C_{X/Z}$, we take
$0\leq G\sim_{\R,Z}-K_X+s(K_X+B)$ big over $Z$ for some $s\in\R$.
For $0<t\ll1$, $\Delta=(1-t)B+tG$ is a big klt boundary over $Z$ and
$$
 K_X+\Delta\sim_{\R,Z}(1-t+ts)(K_X+B).
$$
Hence $\mathcal U_{X/Z}$ consists of positive multiples of adjoint
classes of klt pairs with big boundary over $Z$. In particular it is convex.

For such a pair we write $\Delta\sim_{\R,Z}B_0+A$ with $(X,B_0)$
klt and $A$ ample over $Z$. If $[K_X+\Delta]=\mu[D]$, $\mu>0$,
then $\mu D'-(K_X+B_0)$ is ample over $Z$ for $[D']$ near $[D]$.
Adding a general effective representative to $B_0$, we see that
$\mathcal U_{X/Z}$ is open.

In Theorem~\ref{thm:relative-vary} we already have
$\mathcal K\subseteq\mathcal U_{X/Z}$. In Theorem~\ref{thm:vary},
let $\alpha=[D]$ be a limit of $\alpha_j=[K_X+B_j]\in\mathcal K$
for $\eps$-lc pairs $(X,B_j)$. Since $\alpha\in\mathcal C_X$ and $h$
is small, $-K_{X'}+s h^*D$ is big for some $s\in\R$.
Let $Q$ be a compact neighborhood of $[-K_{X'}+s h^*D]$ in the big cone.
Since $[B_{j,X'}]=h^*\alpha_j-[K_{X'}]$ is bounded, a single very
ample divisor $H$ makes $H-B_{j,X'}$ and $H-G$ pseudo-effective
for all $j$ and all $G\geq0$ with $[G]\in Q$. The pairs
$(X',B_{j,X'})$ are $\eps$-lc. By C.~Birkar's threshold bound \cite[Theorem~1.8]{Bir21} we fix
$0<t<1$ such that $(X',B_{j,X'}+tG)$ is klt for all such $j,G$
and $\mu=1-t+ts>0$. For $j\gg0$ we take
$$
 0\leq tG_j\sim_\R\mu h^*D-K_{X'}-(1-t)B_{j,X'}.
$$
Indeed, after division by $t$ the class on the right is
$$
 [-K_{X'}+s h^*D]+\frac{1-t}{t}h^*(\alpha-\alpha_j)\in Q.
$$
Then $\Delta'=(1-t)B_{j,X'}+tG_j$ is a big klt boundary.
For $\Delta=h_*\Delta'$ we have $K_X+\Delta\sim_\R\mu D$.
Since $h$ is small, $K_{X'}+\Delta'=h^*(K_X+\Delta)$.
Hence $(X,\Delta)$ is klt with $\Delta$ big and $\alpha\in\mathcal U_X$.

By compactness and convexity there is a rational polytope
$\mathcal P_0\subseteq\mathcal U_{X/Z}$ whose interior contains
the closure of the given adjoint classes.

\smallskip
\noindent\textit{Step 2. Descent.}
For each vertex $\alpha_j$ of $\mathcal P_0$ we take a klt pair
$(X,\Delta_j)$ with $\Delta_j$ big over $Z$ and
$[K_X+\Delta_j]=\mu_j\alpha_j$, $\mu_j>0$.
Let $\mathcal Q$ be the convex hull of the strict transforms
$\Delta_{j,X'}$. For $[D]=\sum_j\lambda_j\alpha_j\in\mathcal P_0$,
where $\lambda_j\geq0$ and $\sum_j\lambda_j=1$, we set
$$
 B=\frac{\sum_j(\lambda_j/\mu_j)\Delta_j}{\sum_j\lambda_j/\mu_j},
 \qquad [K_X+B]=\frac{[D]}{\sum_j\lambda_j/\mu_j}.
$$
Then $(X,B)$ is klt and $B_{X'}\in\mathcal Q$. We can run a
$D$-MMP as a $(K_X+B)$-MMP. By Lemma~\ref{lem:descent}, the same
steps are possible for any klt pair whose adjoint class is a
positive multiple of $[D]$.

By Lemma~\ref{lem:lift}, any finite sequence of birational steps
lifts to an MMP on $X'$ with boundary in $\mathcal Q$.
Since $(X_i,B_i)$ is klt, $h_i\colon X_i'\to X_i$ is small and
$$
 K_{X_i'}+B_{X_i'}=h_i^*(K_{X_i}+B_i).
$$
As $\mathcal Q$ consists of klt boundaries big over $Z$, only finitely
many marked $X_i'$ occur by Proposition~\ref{prop:klt}(ii).
The face contracted by $h_i$ is generated by
$(K_{X_i'}+B_{X_i'})$-trivial rays. For any next extremal contraction
$g\colon X_i\to T$, including a Mori fiber space, $gh_i$ contracts
a face generated by nonpositive rays. By the same proposition
there are only finitely many such faces. The first face determines
the marked $X_i$ and the two faces determine $g$.

Since a marking determines the pushforward of $B$, no marking recurs
by Lemma~\ref{lem:graph}. Hence the lengths are uniformly bounded.
\end{proof}

\begin{proof}[Proof of Theorem~\ref{thm:vary}(iii)]
Let $\mathcal P=\mathcal P_0\cap\mathcal K$, where $\mathcal P_0$
is the polytope of Step~1. By Step~2 it suffices to find the
hyperplanes.

The argument works over $Z$. For each of the finitely many contractions
$f_i\colon X_i\to T_i$ in Step~2, let $C$ be an integral curve on its ray. By
Lemma~\ref{lem:descent}, $[D]\mapsto D_i\cdot C$ is a rational
linear form on $N^1(X/Z)$, where $D_i$ is the transform of $D$.

Suppose $[D],[D']\in\mathcal P_0$ have the same signs for all these
forms. After any common initial segment, a $D_i$-negative ray is
also $D_i'$-negative. For a birational step, $D_i-cD_i'$ descends
to $T_i$ for some $c>0$ by Lemma~\ref{lem:descent}. Hence
$D_{i+1}'$ is ample over $T_i$ because $D_{i+1}$ is.
By induction and symmetry the same MMP sequences are possible,
including the final Mori fiber spaces.

The kernels of the nonzero forms cut $\mathcal P_0$ and hence
$\mathcal P$ into cells with constant signs on their relative
interiors. By positive rescaling the same holds on
$\R_{\geq0}\mathcal P$ away from the origin. For any polytope
$\mathcal K$, the same hyperplanes cut $\mathcal K$ into cells
on whose relative interiors the given pairs admit the same MMP
sequences.
\end{proof}

For $B=0$ and $-K_X$ big, K.~Hashizume proved the bound
in Theorem~\ref{thm:vary}(ii) \cite[Corollary~1.5]{Hash}.

\begin{corollary}\label{cor:vary}
Let $X$ be a normal projective variety of dimension $n>0$ and let $\eps>0$.
Let $(X,B)$ vary among $\eps$-lc pairs with $-(K_X+B)$ big.
Then the $(K_X+B)$-MMPs have uniformly bounded length and only
finitely many marked models and marked Mori fiber spaces occur.

If $-K_X$ is big as a Weil divisor, it suffices that $-(K_X+B)$ be
pseudo-effective or, more generally, that $B\cdot H^{n-1}\leq v$
for a fixed very ample divisor $H$ on $X$ and $v>0$.
\end{corollary}
\begin{proof}
If $-(K_X+B)$ is big for one such pair, then $-K_X$ is big.
If $-(K_X+B)$ is pseudo-effective, then
$B\cdot H^{n-1}\leq -K_X\cdot H^{n-1}$.
Hence it suffices to assume that $-K_X$ is big and the degrees
of the boundaries are bounded. For some $m>0$, $K_X+mH$ is linearly
equivalent to an effective Weil divisor. Thus $K_X+B+mH$ is a
pseudo-effective $\R$-Cartier divisor of bounded degree. The
bounded-degree slice of the pseudo-effective cone is compact.
Hence the classes $[K_X+B]$ have compact closure in
$\mathcal C_X=N^1(X)$, where we can take $s=0$ in Theorem~\ref{thm:vary}.
\end{proof}

\begin{corollary}\label{cor:lc-scaling}
Let $X$ be a normal projective variety of klt type and let
$\mathcal H\subset\operatorname{Amp}(X)$ be compact. Let $(X,B)$
vary among the lc pairs with $-(K_X+B)$ pseudo-effective and
$A$ among the ample $\R$-Cartier divisors with $[A]\in\mathcal H$.
Then only finitely many sequences occur in $(K_X+B)$-MMPs
with scaling of $A$, including the final Mori fiber spaces.
\end{corollary}
\begin{proof}
We can assume $K_X+B\not\equiv0$. Let $L$ be a fixed ample Cartier
divisor on $X$ and $n=\dim X$. We normalize by degree and write
$$
 r_B=-(K_X+B)\cdot L^{n-1},\qquad d_B=\frac{[K_X+B]}{r_B}.
$$
As in Corollary~\ref{cor:vary}, $r_B>0$ and the classes $d_B$
have compact closure.

For each scaling number $\lambda_i$ the divisor $K_X+B+\lambda_iA$
is pseudo-effective. Indeed, its transform on $X_i$ is nef. At each
step $j<i$ the difference of the two pullbacks in \eqref{eq:graph}
for this divisor is $(1-\lambda_i/\lambda_j)R_j\geq0$ by
Lemma~\ref{lem:descent}.
Intersecting with $L^{n-1}$ and using compactness of $\mathcal H$,
we obtain a uniform $\delta>0$ such that
$$
 \frac{\lambda_i}{r_B}\geq\frac{1}{A\cdot L^{n-1}}>\delta .
$$
By Lemma~\ref{lem:descent}, for $j=i,i+1$ we have
$$
 K_{X_j}+B_j+\delta r_B A_j\equiv_{T_i}
 \left(1-\frac{\delta r_B}{\lambda_i}\right)(K_{X_j}+B_j).
$$
For a Mori fiber space we take only $j=i$. Hence any klt pair
on $X$ whose log canonical class is a positive multiple of
$d_B+\delta[A]$ admits the same steps without scaling.

Let $P$ be the compact closure of the classes $d_B+\delta[A]$.
By compactness of the scaling classes in the ample cone, for
$x\in P$ we can fix one such class so close to $x$ that $x-d_B$
is ample. Then $r_Bx-[K_X+B]$ is ample.
Moving $B$ slightly towards a fixed klt boundary, we obtain a klt
pair $(X,B')$ such that $r_By-[K_X+B']$ is ample for all $y$ in a
compact neighborhood $V$ of $x$. Adding a general effective
representative of this class to $B'$ yields a klt pair
$(X,\Delta)$ with $[K_X+\Delta]=r_By$. On a fixed small
$\Q$-factorialization $h\colon U\to X$ the transform of $\Delta$
is big, so $r_BV\subset\mathcal C_X$ with $s=1$.

We apply Theorem~\ref{thm:relative-vary} and the variation argument
to $r_BV$. This proves finiteness for classes in $V$ up to positive
rescaling. Finitely many such neighborhoods cover $P$.
\end{proof}

\begin{example}\label{ex:epsilon}
\textbf{No uniform positive lower bound on log discrepancies.}
All three conclusions of Theorem~\ref{thm:vary} can fail for klt pairs.
For each $n\geq4$ we construct a smooth projective variety $X$ of
dimension $n$ and klt pairs $(X,B_r)$ with $B_r$ and $-(K_X+B_r)$
big $\Q$-divisors.
For each $r\geq1$, some $(K_X+B_r)$-MMP has at least $r$ flips
even with ample scaling depending on $r$. The adjoint classes
belong to a fixed rational polytope in $\mathcal C_X=N^1(X)$ but
converge to a class outside $\mathcal U_X$.

\smallskip
\noindent\textbf{Flops on a Wehler hypersurface.}
Let $V\subset(\mathbb P^1)^n$ be a very general hypersurface of
multidegree $(2,\ldots,2)$. Then $V$ is smooth, $K_V\sim0$ and the
coordinate classes $h_j$ form a basis of $N^1(V)$ by Lefschetz.
Projection away from the $j$-th factor has degree two.
The fibers of positive dimension are lines over the common zero
locus of the three coefficients of the quadratic. This locus is nonempty
of codimension three, so the Stein factorization contracts the lines
by a small morphism $\pi_j\colon V\to T'_j$. These $n$ rays are
dual to the nef classes $h_j$ and generate $\overline{\NE}(V)$.

By S.~Cantat and K.~Oguiso \cite[Theorem~3.3 and its proof]{CO},
the deck involution $\iota_j$ acts by
$$
 (\iota_j)_*h_j=-h_j+2\sum_{\ell\ne j}h_\ell,\qquad
 (\iota_j)_*h_\ell=h_\ell\quad(\ell\ne j).
$$
For the deck involution $\sigma_j$ of $T'_j$, let
$\pi_j^+=\sigma_j^{-1}\circ\pi_j$. Then $\pi_j^+\circ\iota_j=\pi_j$
and $(\iota_j)_*h_j\equiv_{T'_j}-h_j$, so $\iota_j$ is the flop of $\pi_j$.
Let $A=L_0=\sum_jh_j$ and $H=\sum_{j\geq3}h_j$. For $k\geq1$,
let $j_k=1$ for odd $k$ and $j_k=2$ for even $k$. By induction,
$$
 L_k:=(\iota_{j_k})_*L_{k-1}
 =-(2k-1)h_{j_k}+(2k+1)h_{3-j_k}+(2k^2+1)H .
$$
Each $L_k$ is big and movable. Flopping its unique negative ray
takes $L_k$ to $L_{k-1}$.

\smallskip
\noindent\textbf{The projective bundle and the boundaries.}
As in \cite[Example~4.5.9]{Fuj17}, we take
$p\colon X=\mathbb P_V(\cO_V\oplus\cO_V(A))\to V$.
Let $S$ be the section of the trivial quotient and $\xi$ the
tautological divisor. Then
$$
 S\sim\xi-p^*A,\qquad K_X+S\sim-\xi,\qquad \xi|_S\sim0 .
$$
The linear system $|\xi|$ maps $X$ birationally onto the cone over
$V$ and contracts $S$ to the vertex. Let $X\to Z$ be the contraction in the Stein
factorization. Both $\xi$ and $-K_X\sim\xi+S$ are big.

For $m\gg0$ we take $0\leq Q_r\sim_\Q mL_r-A$. For sufficiently
small $b=b_r\in\Q_{>0}$ let $B_r=(1-b)S+bp^*Q_r$. Then
\begin{equation}\label{eq:bundle}
 D:=K_X+B_r\sim_{\Q}-(1+b)\xi+bm p^*L_r,\qquad
 D|_S\sim_{\Q}bmL_r .
\end{equation}
Since $(X,S)$ is purely log terminal (plt), we see on a log
resolution of $(X,S+p^*Q_r)$ that $(X,B_r)$ is klt.
By \eqref{eq:bundle}, $-D$ is big. For $0<c\ll b$, $bQ_r-cA$ is big,
so $B_r\sim_\Q(1-b-c)S+c\xi+p^*(bQ_r-cA)$ is big as well.
We let the log discrepancy $b_r$ of $S$ tend to zero fast enough
that $[D]\to[-\xi]$. If $K_X+\Delta\equiv-c\xi$ with $\Delta\geq0$
and $c>0$, then for $u=\operatorname{mult}_S\Delta$ we have
$0\leq(\Delta-uS)|_S\equiv(u-1)A$. Hence $u\geq1$ and
$[-\xi]\notin\mathcal U_X$.

\smallskip
\noindent\textbf{Unbounded length with ample scaling.}
Each flip below induces at most one of the $r$ flops taking
$L_r$ to $L_0$ on $S$.
For a general effective $\Q$-divisor $G\sim_\Q2n\xi$, $(X,B_r+G)$
is klt since $|\xi|$ is base point free. We run a $(D+G)$-MMP
with scaling of an ample Cartier divisor $H_0$.

Inductively $(X_i,B_{r,i})$ is klt and $\xi_i$ is pulled back from
an ample Cartier divisor on $Z$. Each $(D_i+G_i)$-negative ray
is $D_i$-negative, hence spanned by a curve $C$ with
$0\leq2n\xi_i\cdot C<-D_i\cdot C\leq2n$ by the length of extremal rays.
Hence $\xi_i\cdot C=0$ by integrality. The contraction
$g_i\colon X_i\to T_i$ is over $Z$ and the step is a $D_i$-flip
since $X_i\to Z$ is birational and $D_i$ is movable over $Z$
by \eqref{eq:bundle}.

Suppose $S_i\simeq V$ and $D_i|_{S_i}\sim_\Q bmL_k$, starting with
$k=r$. The flips are crepant for $(X,S)$ since $K_X+S\sim_{\Q,Z}0$.
Hence $(X_{i+1},S_{i+1})$ is plt and $S_{i+1}$ is normal
\cite[Chapter~5]{KM}. Let $W_i$ be the normalization of $g_i(S_i)$.
In $S_i\to W_i\leftarrow S_{i+1}$ the left map is an isomorphism
or contracts the unique $L_k$-negative ray, in which case $k>0$
and the map is $\pi_{j_k}$.

By adjunction $K_{S_{i+1}}+\Theta\sim_\Q0$ with $\Theta\geq0$.
A nowhere vanishing top form on $S_i$ defines an effective
$K_{S_{i+1}}$ containing all prime divisors exceptional over $S_i$.
By projectivity $K_{S_{i+1}}=\Theta=0$. Since the left map is small,
a divisor contracted on the right would be exceptional over $S_i$.
Hence both maps are small.

The images of the ambient exceptional loci have dimension at most
$n-3$, so their inverse images under the finite map $W_i\to T_i$
have codimension at least two. By smallness the restrictions of
$D_i$ and $D_{i+1}$ correspond under strict transform.
If the left map is an isomorphism, so is the right since $W_i$
is smooth, and $k$ stays the same. Otherwise both $D_{i+1}|_{S_{i+1}}$
and $(\iota_{j_k})_*(bmL_k)$ are ample over $W_i$. By uniqueness
of the flip the right map is $\pi_{j_k}^+$. Hence $S_{i+1}\simeq V$
and $D_{i+1}|_{S_{i+1}}\sim_\Q bmL_{k-1}$.

By Proposition~\ref{prop:klt}(i) the $(D+G)$-MMP terminates.
On the final model $D_i$ is nef over $Z$. Since $S_i$ maps to a
point of $Z$, $L_k$ is nef and $k=0$. Each flip lowers $k$ by at
most one, so at least $r$ flips occur.

For the scaling numbers $\lambda_i>0$ of this MMP we take an integer
$N_r\geq2n/\min_{0\leq i<r}\lambda_i$. Then
$$
 D_i+\lambda_i(H_{0,i}+N_r\xi_i)
 \equiv (D_i+G_i+\lambda_i H_{0,i})+(N_r\lambda_i-2n)\xi_i .
$$
For $i<r$ both terms on the right are nef and trivial on the
flipping ray. Since $D_i$ is negative on that ray, the first $r$
flips start a $D$-MMP with scaling of $H_0+N_r\xi$.

These flips yield $r+1$ distinct marked models by Lemma~\ref{lem:graph}.
A finite decomposition with constant MMP sequences on relative
interiors would bound all lengths by Proposition~\ref{prop:klt}(i)
applied to one $B_r$ in each relevant cell.
\end{example}

\begin{example}\label{ex:omega}
\textbf{No uniform positivity.}
All three conclusions of Theorem~\ref{thm:vary} can fail for
$1/2$-lc pairs whose big adjoint classes approach a nonzero semiample
class outside $\mathcal C_V$. The $r$-th pair below requires exactly
$r$ flips even with a fixed ample scaling divisor.

With $V,A,H,L_r$ as in Example~\ref{ex:epsilon}, we take
$0\leq D_r\sim_\Q L_r/(2r^2+1)$. Since $A-D_r$ is nef,
by \cite[Theorem~1.8]{Bir21} we can fix $c\in\Q_{>0}$ such that
$(V,2cD_r)$ is klt for all $r$. Hence $(V,cD_r)$ is $1/2$-lc.
The classes $[K_V+cD_r]$ belong to the rational square
$c[H]+[-c,c][h_1]+[-c,c][h_2]$ and tend to $c[H]$.
Since $K_V\sim0$ and $H$ is semiample but not big,
$c[H]\notin\mathcal C_V$.

The only negative ray at each step takes $L_k$ to $L_{k-1}$,
and $L_0$ is ample. All final models are isomorphic to $V$.
Their markings are distinct because the reduced words have different
lengths and $\operatorname{Aut}(V)$ is trivial
\cite[Theorem~3.3]{CO}. The unbounded lengths rule out a finite
decomposition as in Theorem~\ref{thm:vary}(iii).
\end{example}

\smallskip
\noindent\textbf{Acknowledgments.}
The first-named author is supported by Overseas High-Level Young
Talent Recruitment Programs and is partially supported by the
Chongqing Natural Science Foundation Innovation and Development
Joint Fund CSTB2023NSCQ-LZX0031.

\pagebreak[3]
\begingroup
\renewcommand{\addcontentsline}[3]{}

\endgroup
\bigskip
\end{document}